\documentclass[a4paper, 11pt]{amsart}

\usepackage[hidelinks]{hyperref} % Always load this: clickable links and PDF reader navigation bar
\usepackage{calc} % For layout calculations involving TeX length units (template title page)
\usepackage{graphicx} % For embedding image files (JPEG, PNG, PDF)
\usepackage{subcaption} % For subfigures
\usepackage{tikz} % For drawing diagrams and other complex vector graphics
\usetikzlibrary{calc,intersections,through,backgrounds,angles,ext.topaths.arcthrough}

\usepackage[T1]{fontenc}

\usepackage[finnish,swedish,english]{babel}

\usepackage{csquotes} % This package is suggested by 'babel'

\usepackage{biblatex}
\usepackage{mathtools} % Extended mathematics support (this package extends amsmath)
\usepackage{amssymb} % More mathematical symbols
\usepackage{amsfonts} % Blackboard bold mathematics font

\usepackage{amsthm}
\theoremstyle{plain}
\newtheorem{theorem}{Theorem}[section] % Theorems are numbered within chapter and section
\newtheorem{lemma}[theorem]{Lemma} % Lemmas etc. follow the same numbering as theorems
\newtheorem{corollary}[theorem]{Corollary} % Lemmas etc. follow the same numbering as theorems
\newtheorem{proposition}[theorem]{Proposition} % Lemmas etc. follow the same numbering as theorems
\theoremstyle{definition}
\newtheorem{definition}[theorem]{Definition}
\theoremstyle{remark}
\newtheorem{remark}[theorem]{Remark}
\newtheorem{example}[theorem]{Example}

\newcommand{\R}{\mathbb{R}}

\newcommand{\N}{\mathbb{N}}

\title{Reconstructing  the metric from relative distance comparisons}

\author{Matti Lassas}
\address{}
\email{}
\author{Meri Laurikainen}
\address{}
\email{}
\author{Pekka Pankka}
\address{}
\email{}

\begin{document}

  \begin{abstract}
We study the inverse problem of recovering a metric from relative distance comparisons. Given a metric space $(X,d)$, consider the ternary relation
$$
E_d
=
\left\{
(x,y,z)\in X^3 :
d(x,y)\leq \min\{d(x,z),d(y,z)\}
\right\},
$$
which records whether two points are at least as close to each other as either is to a third point. We prove that if $(M,g)$ is a complete, connected Riemannian manifold with Riemannian distance $d_g$, then $E_{d_g}$ determines $d_g$ up to a global scaling factor. More precisely, if $d$ is the distance of another complete Riemannian metric on $M$
satisfying
$$
E_d=E_{d_g},
$$
then there exists a constant $C>0$ such that
$$
d(x,y)=C d_g(x,y).
$$
This rigidity is specific to the Riemannian setting and fails already for general three-point metric spaces.

The proof yields an intrinsic reconstruction procedure based only on the comparison relation. Moreover, we prove the Lipschitz stability of the forward map $d\mapsto E_d$ for geodesic length spaces: the Hausdorff distance between the comparison sets is controlled by the uniform distance between the corresponding metrics.
\end{abstract}

\pagestyle{plain}
\maketitle

\setcounter{tocdepth}{1}
\tableofcontents

\section{Introduction}

We consider the inverse problem of constructing a Riemannian manifold $(M,g)$ from the relative distance data
that consists of the  set $M$, given as a set of points (that is, without its topology, coordinate atlas, or its distance function) and the ternary relation
\[
E_d = \left\{ (x,y,z) \in M^3 \mid d(x,y) \le \min \left\{ d(x,z),d(y,z)\right\}\right\},
\]
where $d=d_g= d_{(M,g)}$ is the Riemannian distance on $(M,g)$. The interpretation of the data $E_d$ is that we know, which triples $(x,y,z)$ in $M$ have the property that $x$ and $y$ are at least as close to each other as they are to $z$.
In this article, we show that the problem is uniquely solvable and that the map from the Riemannian manifold to these data is stable.

Our main result can be summarized as follows.
\begin{theorem}
	\label{the:main theorem}
	Let $(M,g)$ be a complete, connected Riemannian manifold and $d_g$ its distance metric.
	Suppose $d$ is the distance function of another complete, $C^\infty$-smooth Riemannian metric 
    on $M$ for which $E_d = E_{d_g}$.
	Then there exists a constant $C>0$ having the property that $d(x,y) = Cd_g(x,y)$ for all $x,y\in M$.
\end{theorem}

Recall that metric spaces $(X,d)$ and $(X,d')$ are \emph{similar} if there exists a constant $C>0$ for which $d'(x,y) = Cd(x,y)$ for all $x,y\in X$. Thus we may rephrase the statement by saying that \emph{in the class of complete and connected Riemannian manifolds the triangle data detects the similarity class of the Riemannian distance function}. It should be noted that a similar claim fails for more general metric spaces; see Proposition \ref{prop:counterexample}.

We formulate the Lipschitz stability of this forward problem as follows.
\begin{theorem}
\label{the:stability-intro}
    Let $(M,g_1)$ be a complete Riemannian manifold with Riemannian distance metrics $d_1$. Suppose $g_2$ is another complete metric on $M$ with Riemannian distance metric $d_2$.
	Then
	\begin{equation*}
		d_{H_{d_1}} ( E_{d_1}, E_{d_2} )\le 6 \sup_{x,y\in M} \left\lvert d_1(x,y)-d_2(x,y)\right\rvert,
	\end{equation*}
	where $d_{H_{d_1}}$ is the Hausdorff distance for sets in $M^3$ induced by the metric $d_1$.
\end{theorem}

\subsection{Background of the problem}

Heuristically, the identification problem in Theorem \ref{the:main theorem} asks what information can we gleam from knowing the relative sizes of distances $d(x,y)$ between points in a metric space $X$? Apart from relation $E_d$ in Theorem \ref{the:main theorem}, this problem has been considered in the literature for isotonic (or ordinal) embeddings. Recall that an embedding $f\colon X \to \R^n$ is \emph{isotonic} if 
\begin{equation}
	\label{eq:isotonic}
	d(x,y) < d(z,w) \text{ implies } \big\|f(x)-f(y)\big\| < \big\|f(z)-f(w)\big\|.
\end{equation}
Further, an embedding $f\colon X\to \R^n$ is \emph{weakly isotonic} if  \eqref{eq:isotonic} holds for all triples $x,y,w$ in $X$ and $z=x$. 
We refer to classical papers of Kruskal \cite{kruskal1, kruskal2} on isotonic embeddings and recall merely a recent result of Kleindessner and von Luxburg \cite{KleindessnervonLuxburg} solving the identification problem in the Euclidean case: \emph{Let $U\subset \R^n$ be an open and connected set and $f\colon U\to \R^n$ is a weakly isotonic function, then there exists a unique similarity $F\colon \R^n\to \R^n$ that extends $f$}.

Theorem \ref{the:main theorem} generalizes this result for isotonic embeddings $f \colon M\to \R^n$, where $M$ is a Riemannian manifold. In this case, existence of an isotonic embedding implies that $M$ is a flat manifold. 

\begin{corollary}
Let $M$ be a Riemannian $n$-manifold, which admits an isotonic embedding into $\R^n$. Then $M$ is a flat manifold.
\end{corollary}

The proof of this corollary follows by combining Theorem \ref{the:main theorem} with characterization of flat submanifolds of $\R^n$. Indeed, by Theorem \ref{the:main theorem} such an isotonic embedding is a metric similarity and, after rescaling, we may assume the map $f$ to be a metric isometry. Since a metric isometry maps geodesics to geodesics, we conclude that $f(M)$ is a totally geodesic submanifold of $\R^n$. Hence $M$ is a flat manifold.

\subsection{Connections to other inverse problems}

Let us consider related constructions for other problems.
Several geometric inverse problems are solved by first realizing the
unknown manifold as an abstract space of objects derived from the observation, recovering the topology of this set,
and subsequently identifying geodesic curves before determining the
metric. 

This reconstruction strategy appears in the study of Gel'fand's inverse boundary spectral problem solve in using Boundary Control method
pioneered by 
Belishev \cite{Belishev} in domains of $\mathbb R^n$ and generalized later for Riemannian manifolds $(M,g)$ with boundary in \cite{Belishev-Kurylev}.
Kurylev~\cite{Kurylev1997} showed how boundary spectral information leads to the boundary distance map. This geometric reduction was further developed~\cite{KKL} where one analyses the reconstruction of the topology, differentiable coordinate atlas (i.e. smoot structure) and the Riemannian metric of the manifold from the un-indexed collection of the boundary distance functions $\{r_x\in C(\partial M):\ x\in M\}$, where $r_x:\partial M\to \mathbb R$, $r_x(z)=d_{(M,g)}(x,z)$.

For a closed Riemannian manifold $(M,g)$ the  reconstruction of the topology, the smooth
structure and the Riemannian metric from the unlabeled distance-difference functions
$D_x(z_1,z_2)=d_g(x,z_1)-d_g(x,z_2)$, $z_1,z_2\in U$, $x\in M$ measured on a known region with
nonempty interior $U\subset M$ was analyzed in \cite{LassasSaksala2019}. There, one identifies the images of minimizing geodesic
segments; geodesic equivalence, together with the known metric on the
observation region, yields the Riemannian metric. De~Hoop and
Saksala~\cite{deHoopSaksala2019} adapt the above reconstruction strategy to
boundary distance-difference measurements on compact manifolds whose
boundaries satisfy a visibility condition.
Ivanov \cite{Ivanov-dist-diff}  solved the analogous problem for compete manifolds and analyzed the stability of the solution of the inverse problem.

A particularly direct example is the reconstruction from scattering
data of internal sources in \cite{LassasSaksalaZhou2018}. For non-trapping compact Riemannian
manifolds with strictly convex boundary and a suitable genericity
assumption on the metric, the unlabeled family of sets of geodesic
exit directions first determines a homeomorphic copy of the manifold.
Geodesic images and their incidence with the reconstructed points are
then used in recovering the smooth structure and, ultimately, the
Riemannian metric. Thus, geodesic recovery is an intermediate step,
not merely a consequence of already knowing the metric.

An analogous approach appears in inverse problems for Lorentzian space-times.
In \cite{KurylevLassasUhlmann2018} one uses the earliest
light observation sets to reconstruct the topology and smooth structure
of an observable region, and then identify null-geodesic segments
whose tangent directions determine the conformal class of the metric.
Hintz and Uhlmann~\cite{HintzUhlmann2019} develop a corresponding
boundary reconstruction, allowing reflected light rays under their
null-convexity, source-separation, and nonconjugacy assumptions.
In these Lorentzian constructions, the geodesic information consists
of unparametrized null geodesics: the light-observation data determine
the conformal geometry, but do not in general determine the conformal
factor or affine parametrizations.

Let us also consider the applications of our results for a travel-time inverse problem for the 
Riemannian wave equation.
The data considered in this paper may be viewed as an ordinal
version of travel-time data.  For the Riemannian wave equation with point sources,
$(\partial_t^2-\Delta_g)\Phi_y(x,t)=\delta_(x)$, Tataru's unique continuation
theorem \cite{Tataru} implies that the support of Green's function
$\Phi_y(\cdot,\cdot)$ determines the
the distance $d_g(x,y)$. Indeed, the distance is equal to the first arrival time of a wave emitted
at $y$ and observed at $x$.  Thus the relation
\[
 (x,y,z)\in E_{d_g}
\]
records only the information that the first arrival time between
$x$ and $y$ is no larger than either of the two other pairwise
first arrival times.  Our main theorem shows that this
purely relational information determines the Riemannian distance
up to one global scaling factor.

Thus, once the manifold has been represented by its travel-time
functions, the numerical distances between these functions may be
discarded: their ternary comparison relation already determines the
metric up to scale.

\subsubsection*{Organization of the article}

This article is organized as follows. In Section \ref{sec:counterexample}, we show that the identification of the similarity class of the metric does not hold for general metric spaces. 

In Section \ref{sec:geom-preli}, we introduce first the key notions of closed and open semiballs associated to data $E_d$. Then we discuss briefly the topology induced by open semiballs. We finish the section with a discussion on an adaptation of the classical notion of a bisector to this setting.

In Section \ref{sec:inj-radius}, we develop a method of counting minimizing geodesics connecting two points. This allows us to estimate the injectivity radius at any given point.

In Section \ref{sec:geodesics}, we show that an estimate of the injectivity radius is enough to construct geometric objects like balls and geodesic segments at small scales. We finish this section by reconstructing all geodesics.

In Section \ref{sec:metric}, we show that we can recover the relative speeds of geodesics. This allows us to recover the metric up to a constant multiple. This completes the proof of Theorem \ref{the:main theorem}

In Section \ref{sec:stability}, we show that the map from metrics $d$ to relations $E_d$ is Lipschitz even in the more general setting of geodesic spaces. This proves Theorem \ref{the:stability-intro}.

\section{Similarity class is not unique for general spaces}
\label{sec:counterexample}

We begin by showing that the triangle data $E \subset X^3$ does not determine the similarity class of a general metric space $X$. In fact this property fails already for three point spaces.

\begin{proposition}
\label{prop:counterexample}
There exists a metric space $(X,d)$, consisting of three points, and a metric $d'$ on $X$ having the property that $E_d = E_{d'}$ but $d$ and $d'$ are not similar to each other. 
\end{proposition}

\begin{proof}
    Consider the set $X=\left\{a,b,c\right\}$ consisting of three elements.
	We can describe any metric $X\times X \to [0,\infty)$ on $X$ by a symmetric 3-by-3 matrix. Let $\varepsilon=1/2$ and 
    let $d \colon X\times X \to [0,\infty)$ and $d'\colon X\times X\to [0,\infty)$ be metrics given by matrices
	\begin{equation*}
		\begin{bmatrix}
			0 & 1 & 3 \\
			1 & 0 & 2 \\
			3 & 2 & 0 \\
		\end{bmatrix}
        \quad \text{and} \quad
        \begin{bmatrix}
			0 & 1+\varepsilon & 3 \\
			1+\varepsilon & 0 & 2+\varepsilon \\
			3 & 2+\varepsilon & 0 \\
		\end{bmatrix}, 
	\end{equation*}
    respectively.
    Clearly metrics $d$ and $d'$ are not similar to each other.
	It is also easy to check that
    \[
    E_d = E_{d'} = \{ (a,b,c), (b,a,c)\} \cup\{(u,u,v):u,v\in X\}.
    \]
    The claim follows.
\end{proof}

More generally, if $(X,d)$ is a metric space and $f\colon [0,\infty ) \to [0,\infty )$ is any strictly increasing subadditive function for which $f(x) = 0$, then $\widetilde d(x,y) = f(d(x,y))$ defines another metric on $X$ for which $E_d = E_{\widetilde d}$.

\section{Geometric preliminaries}
\label{sec:geom-preli}

We introduce now the key geometric notions we use throughout the article: semiballs and bisectors. After these introducing these notions, we discuss properties of midpoints in terms of semiballs. 

In what follows, $X$ is the metric space $(X,d)$ and $E=E_d$ the collection of triangles. 

\subsection{Closed semiballs}

\newcommand{\cSB}{\overline{\mathrm{SB}}}

Heuristically, a semiball about a point $x\in X$ contains all points closer to $x$ than to another given point $y\in Y$. The precise definition reads as follows. Note that, since $E\subset X^3$ is a closed set, the notion of closed semiball stems more naturally in this context. 

\begin{definition}
    Given $x,y\in X$, we call
 	\begin{equation*}
		\cSB(x,y) = \left\{z\in X : (z,x,y)\in E_d\right\} 
	\end{equation*}
    a \emph{closed semiball centered at $x$ avoiding $y$}.
\end{definition}
\begin{figure}[htb]
	\centering
	\begin{tikzpicture}
		\draw[white] (0,0) arc[radius = 2, start angle = -120, end angle = 120] -- cycle;
		\fill[black!10] (0,0) arc[radius = 2, start angle = 300, end angle = 60] -- cycle;
        \draw[black] (0,0) arc[radius = 2, start angle = 300, end angle = 60] -- cycle;
		\filldraw (-1, {sqrt(3)}) circle(1.5pt);
		\node[right] at (-1, {sqrt(3)}) {$x$};
		\filldraw (1, {sqrt(3)}) circle(1.5pt);
		\node[right] at (1, {sqrt(3)}) {$y$};
	\end{tikzpicture}
	\caption{The semiball centered at $x\in X$ avoiding $y\in X$}
	\label{fig:semiball-1}
\end{figure}
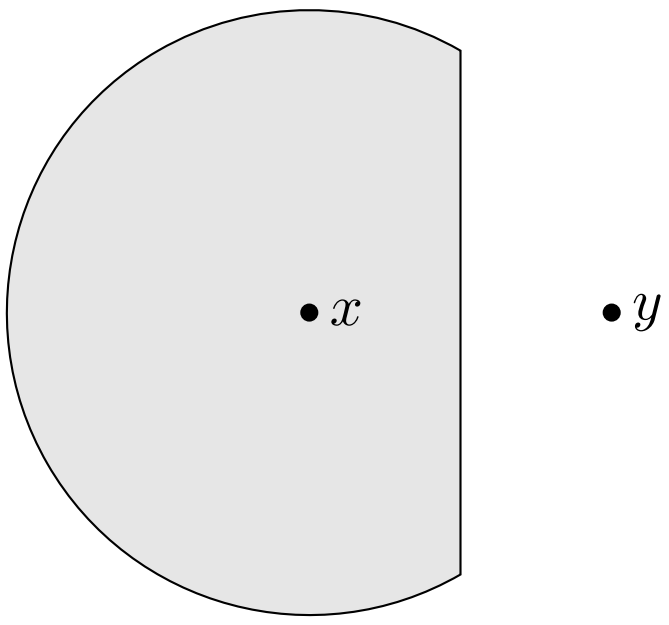

The following characterization of closed semiballs justifies their name; see Figure \ref{fig:semiball-1} for illustration.
\begin{lemma}
	\label{lem:closed semiball}
	Let $x,y\in X$ and $r=d(x,y)$.
	Then
    \begin{enumerate}
    \item  $\cSB(x,y) = \overline B(x,r) \cap \left\{z\in X : d(x,z) \le d(y,z)\right\}$ and
    \item $\overline{B}(x,r/2) \subset \cSB(x,y) \subset \overline{B}(x,r)$.
    \end{enumerate}
    In particular, $\cSB(x,y)$ is a closed subset of $X$.
\end{lemma}
\begin{proof}
    The first claim follows immediately from the definition. Indeed,
    \begin{align*}
        \cSB(x,y) &= \left\{z\in X : d(x,z) \le \min\left\{d(x,y),d(y,z)\right\}\right\}\\
		&= \left\{z\in X : d(x,z) \le d(x,y)\right\} \cap \left\{z\in X : d(x,z) \le d(y,z)\right\}\\
		&= \overline{B}(x,d(x,y)) \cap \left\{z\in X : d(x,z) \le d(y,z)\right\}.
	\end{align*}
    For the second claim, it suffices to prove the first inclusion.	Let $z\in \overline{B}(x,r/2)$.
	Then, by the triangle inequality,
	\begin{equation*}
		d(y,z) \ge \big|d(x,y)-d(x,z)\big| = r-d(x,z) \ge r-r/2 = r/2 \ge d(x,z).
	\end{equation*}
    Thus $z\in \overline{SB}(x,y)$ by the first claim.
\end{proof}

\subsection{Open semiballs}

\newcommand{\SB}{\mathrm{SB}}

The definition of an open semiball is more involved than its closed counterpart. 
\begin{definition}
	Given $x,y\in X$, we denote
	\begin{equation*}
		\SB(x,y) := \left\{z\in X : (x,y,z)\notin E_d\right\}\setminus \left\{z\in X : (z,y,x)\in E_d\right\}.
	\end{equation*}
    the \emph{open semiball centered at $x$ facing away from $y$}.
\end{definition}

Also for open semiballs, we have a description in terms of metric balls.
\begin{lemma}
	\label{lem:open semiball}
	Let $x,y\in X$.
	Let $r=d(x,y)$.
	Then
    \begin{enumerate}
	\item $\SB(x,y) = B(x,r) \cap \left\{z\in X : d(x,z) < d(y,z)\right\}$ and
    \item $B(x,r/2) \subset \SB(x,y) \subset B(x,r)$.
	\end{enumerate}
    In particular, $\SB(x,y)$ is an open subset of $X$.
\end{lemma}
\begin{proof}
    For the first claim, we observe that, by the definition of $E$, $z\in \SB(x,y)$ is equivalent with
	\begin{equation}
		\label{eq:complicated semiball}
		d(x,y) > \min\left\{d(x,z),d(y,z)\right\} \text{ and } d(y,z) > \min\left\{d(x,z),d(x,y)\right\}.
	\end{equation}
	Splitting into four cases depending on which value the minimums equal, one checks that all the cases are contained in $B(x,r)\cap \left\{z\in X : d(x,z) < d(y,z)\right\}$, so
	\begin{equation*}
		\SB(x,y) \subset B(x,r) \cap \left\{z\in X : d(x,z) < d(y,z)\right\}.
	\end{equation*}

	To the other direction, if $z\in B(x,r) \cap \left\{z\in X : d(x,z) < d(y,z)\right\}$, then $d(x,z) < d(x,y)$ and $d(x,z) < d(y,z)$.
	Thus $z$ satisfies \eqref{eq:complicated semiball} and
	\begin{equation*}
		B(x,r) \cap \left\{z\in X : d(x,z) < d(y,z)\right\} \subset \SB(x,y).
	\end{equation*}
    The first claim follows.

    The second claim is analogous to the second claim in Lemma \ref{lem:closed semiball}. We omit the details.
\end{proof}

\subsubsection{Topology generated by open semiballs}

We show that the collection of all open semiballs forms a basis of the topology on $X$ under reasonable assumptions.
This lets us use usual topological concepts without having to worry about how to define them directly from the relation $E$.

\begin{proposition}  
	\label{pro:semiballs are a basis}
	Let $x\in X$ be a point that is not isolated.
	Let $U\subset X$ be a neighbourhood of $x$.
	Then there exists a point $y\in U\setminus \left\{x\right\}$ such that $SB(x,y) \subset U$.
    In particular, semiballs and singletons of the isolated points of $X$ form a basis of the topology of $X$.
\end{proposition}
\begin{proof}
    Let $x\in X$ be a point that is not isolated.
    Let $U$ be a neighbourhood of $x$.
    Since $U$ is a neighbourhood of $x$, there exists $r > 0$ such that $B(x,r) \subset U$.
	Since $x$ is not an isolated point, there exists $y\in B(x,r)$ such that $0<d(x,y)<r$.
	By Lemma \ref{lem:open semiball}, $SB(x,y) \subset B(x,d(x,y)) \subset B(x,r) \subset U$.
\end{proof}

Semiballs alone do not necessarily form even a subbasis of $X$ as the following example shows.
\begin{example}
	Consider $\ell^1$, the space of summable sequences $(a_j)_{j=1}^\infty$, $a_j\in \mathbb R$,  with the $\ell^1$ norm.
	Let $\left\{e_j\right\}_{j=1}^\infty$ be the standard basis of $\ell^1$.
	Let $S = \left\{ te_j \colon 1 < \left\lvert t\right\rvert < 2 \right\} \cup \left\{0\right\}$.
	We will show that, although zero is an isolated point, no finite intersection of semiballs in $S$ equals the singleton containing zero.
	To accomplish this, we show that all semiballs either do not contain 0, or they contain nearly all points from $B(0,1+\varepsilon)$ for some $\varepsilon > 0$.

    Let $te_n, re_m\in S$ for which $n\ne m$.
    Without loss of generality, suppose $\left\lvert t\right\rvert \le \left\lvert r\right\rvert$.
	Then $0\notin SB(re_m,te_n)$ and every $se_k\in S$ with $k\ne n$, $k\ne m$ and $\left\lvert s\right\rvert < \left\lvert t\right\rvert$ is contained in $SB( te_n, re_m)$.

    Let $te_n, re_n \in S$.
	Suppose that $\left\lvert t-r\right\rvert < 1$, then 0 is not in either semiball.
	Suppose that $|t-r| \ge 1$.
	Without loss of generality, suppose that $|t| \le |r|$.
	Then $0\notin SB( re_n,te_n )$ and $se_m\in SB( te_n,re_n )$ for any $m\ne n$ and any $|s|\in (1,2 )$ satisfying $|s| < |t-r|$ and $|s|<|t|$.

    Let $te_n\in S$.
	Then $0\notin SB( te_n,0))$ and $re_m\in SB(0,te_n)$ for all $m\ne n$ and $|r|<|t|$.

	So any finite intersection of semiballs containing 0 also contains nearly all points of $B(0,1+\varepsilon)$ for some $\varepsilon > 0$.
	As this ball is not a singleton, neither is the intersection of the semiballs.
	Thus the collection of all semiballs does not form a subbasis of $S$.
\end{example}

\begin{remark}
	There are some other assumptions we could make that would let us fully determine the topology of $(X,d)$ even in the presence of isolated points, such as $(X,d)$ being compact or a doubling space.
\end{remark}

\subsection{Bisectors}

\newcommand{\Bisec}{\mathrm{Bisec}}

The closed semiballs allow us to identify the set of equidistant points to a given pair $x,y\in X$, we call this set a bisector.
\begin{definition}
	\label{def:bisector}
	Given $x,y \in X$, we call
	\begin{equation*}
		\Bisec(x,y) := \overline{SB}(x,y) \cap \overline{SB}(y,x)
	\end{equation*}
     the \emph{bisector of $x$ and $y$}.
\end{definition}
\begin{remark}
The bisector as defined here does not agree with the usual definition in the literature, the set of points equidistant from a given pair of points.
Instead, the bisector defined here corresponds to a subset of a so-called normal bisector.
\end{remark}
\begin{lemma}
\label{lem:bisector}
\begin{equation*}
    \Bisec(x,y) = \left\{z\in X \mid d(x,z) = d(y,z) \le d(x,y) \right\}
\end{equation*}
\end{lemma}

We use the bisector $\Bisec(x,y)$ to study the midpoints between points $x$ and $y$. Before the definition of midpoint, we make the following observation on the function $z\mapsto d(x,z) + d(z,y)$.
\begin{lemma}
	\label{lem:not a midpoint}
	Let $x,y\in X$ be distinct.
	Let $z\in \Bisec(x,y)$.
	Suppose that $w\in \cSB(x,z) \cap \cSB(y,z)$.
	Then
	\begin{equation*}
		d(x,w)+d(w,y) \le d(x,z)+d(z,y). 
	\end{equation*}
	If, in addition, $w\in \SB(x,z) \cap \SB(y,z)$ then the inequality is strict.
\end{lemma}
\begin{proof}
	Since $w\in \cSB(x,z)$, we have that $d(x,w) \le d(x,z)$.
	Since $w\in \cSB(y,z)$, we have that $d(y,w) \le d(y,z)$.
	Combine these to get the result.

	Since $w\in \SB(x,z)$, we have that $d(x,w) < d(x,z)$.
	Since $w\in \SB(y,z)$, we have that $d(y,w) < d(y,z)$.
	Combine these to get the result.
\end{proof}
In essence, the ``path'' from $x$ to $y$ via $w$ is at least as short that the ``path'' from $x$ to $y$ via $z$, so $z$ can not be the midpoint between $x$ and $y$ if the midpoint between them is unique.

Midpoints are particular points in a bisector $\Bisec(x,y)$.

\begin{definition}
	A point $z \in X$ is a \emph{midpoint of points $x,y\in X$} if $d(x,z) = d(z,y)=\frac{1}{2} d(x,y)$.
\end{definition}

\begin{figure}[htb]
	\centering
	\begin{tikzpicture}
		\fill[black!10] (0,0) arc[radius = 2, start angle = 300, end angle = 60] -- cycle;
		\fill[black!10] (-2,{2*sqrt(3)}) arc[radius = 2, start angle = 120, end angle = -120] -- cycle;
		\draw (0,0) arc[radius = 2, start angle = 300, end angle = 60] -- cycle;
		\draw (-2,{2*sqrt(3)}) arc[radius = 2, start angle = 120, end angle = -120] -- cycle;
		\filldraw (-1, {sqrt(3)}) circle(1.5pt);
		\node[below] (X) at (-1, {sqrt(3)}) {z};
		\filldraw (1, {sqrt(3)}) circle(1.5pt);
		\node[right] (Z) at (1, {sqrt(3)}) {x};
		\draw (-3, {sqrt(3)}) -- (1, {sqrt(3)});
		\filldraw (-3, {sqrt(3)}) circle(1.5pt);
		\node[left] at (-3,{sqrt(3)}) {y};
	\end{tikzpicture}
	\caption{The situation of Proposition \ref{prop:ball from reflected point} illustrated}
	\label{fig:ball from reflected point}
\end{figure}
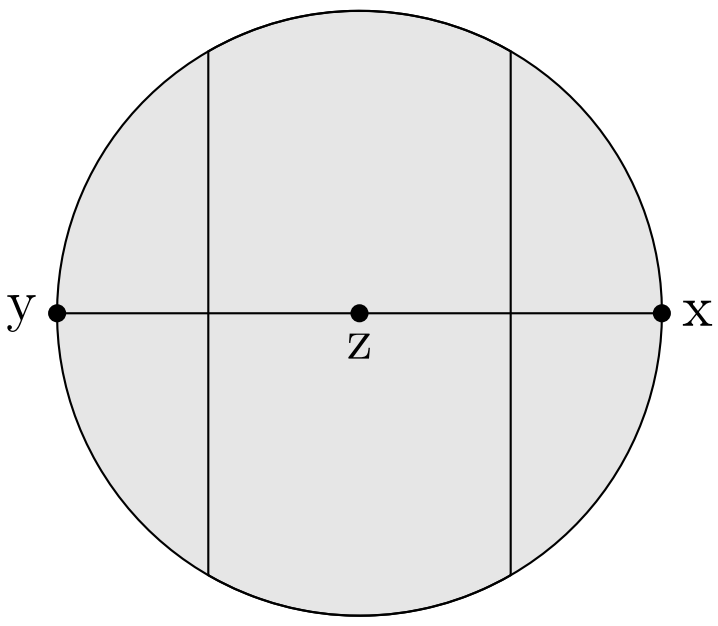

For a midpoint $z\in \Bisec(x,y)$, the metric ball $B(z,d(x,z))$ is the union of semiballs $\SB(z,x)\cup \SB(z,y)$; see Figure \ref{fig:ball from reflected point}.
\begin{proposition}
	\label{prop:ball from reflected point}
    Let $x,y\in X$ be distinct and suppose that $z\in \Bisec(x,y)$ is a midpoint of $x$ and $y$, and let $r=d(x,z)$.
	Then
	\begin{equation*}
		B(z,r) = \SB(z,x) \cup \SB(z,y).
	\end{equation*}
\end{proposition}

We begin the proof of Proposition \ref{prop:ball from reflected point} with a slightly more general result for all points in the bisector $\Bisec(x,y)$.
\begin{lemma}
	\label{lem:ball from semiballs}
	Let $x,y\in X$ be distinct. Let also $z\in \Bisec(x,y)$ and $r=d(x,z)$.
	Then
	\begin{equation*}
		\SB(z,x) \cup \SB(z,y) = B(z,r) \setminus \left(\cSB(x,z) \cap \cSB(y,z)\right).
	\end{equation*}
\end{lemma}
\begin{figure}[htb]
	\centering
	\begin{tikzpicture}[scale=0.75]
		\coordinate (x) at (-1.5,0);
		\coordinate (y) at (1.5,0);
		\coordinate (z) at (0,1.5);
		\useasboundingbox (-4.5,-3) rectangle (4.5,{1.5+1.5*sqrt(2)});
		\node (A1) [name path=A1,circle through=(y)] at (x) {};
		\node (B1) [name path=B1,circle through=(x)] at (y) {};
		\path[name intersections={of=A1 and B1, by={c1,d1}}];
		\node (A2) [name path=A2,circle through=(y)] at (z) {};
		\node (B2) [name path=B2,circle through=(z)] at (y) {};
		\path[name intersections={of=A2 and B2, by={c2,d2}}];
		\node (A3) [name path=A3,circle through=(x)] at (z) {};
		\node (B3) [name path=B3,circle through=(z)] at (x) {};
		\path[name intersections={of=A3 and B3, by={c3,d3}}];
		\filldraw[black, opacity = 0.25] (d3) arc[radius = {1.5*sqrt(2)}, start angle = 345, end angle = 105] -- cycle;
		\filldraw[black, opacity = 0.25] (d2) arc[radius = {1.5*sqrt(2)}, start angle = -165, end angle = 75] -- cycle;
		\filldraw[black!10] (d3) arc[radius = {1.5*sqrt(2)}, start angle = -75, end angle = 165] -- cycle;
		\filldraw[black!10] (d2) arc[radius = {1.5*sqrt(2)}, start angle = 255, end angle = 15] -- cycle;
		\draw (d3) arc[radius = {1.5*sqrt(2)}, start angle = 345, end angle = 105] -- cycle;
		\draw (d3) arc[radius = {1.5*sqrt(2)}, start angle = -75, end angle = 165] -- cycle;
		\draw (d2) arc[radius = {1.5*sqrt(2)}, start angle = 255, end angle = 15] -- cycle;
		\draw (d2) arc[radius = {1.5*sqrt(2)}, start angle = -165, end angle = 75] -- cycle;
		\filldraw (x) circle(1.5pt);
		\node[right] at (x) {x};
		\filldraw (y) circle(1.5pt);
		\node[right] at (y) {y};
		\filldraw (z) circle(1.5pt);
		\node[right] at (z) {z};
	\end{tikzpicture}
	\caption{Illustrating the situation of Lemma \ref{lem:ball from semiballs}}
	\label{fig:semiballs forming a ball}
\end{figure}
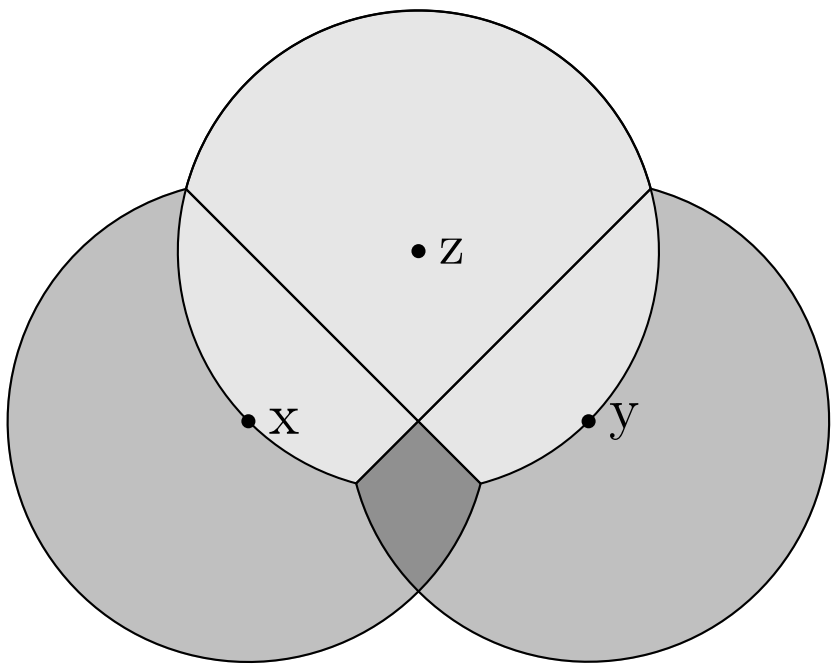
\begin{proof}
    By the definition of bisector, we have that $d(z,x) = d(z,y) \le d(x,y)$. 
	The rest is just noticing that $SB(z,x) = B(z,d(x,z)) \setminus \overline{SB}(x,z)$ and similarly $SB(z,y) = B(z,d(y,z)) \setminus \overline{SB}(y,z)$.
\end{proof}

\begin{proof}[Proof of Proposition \ref{prop:ball from reflected point}]
	Let $w\in \overline{SB}(y,z) \cap \overline{SB}(x,z)$.
	Since $d(y,w) \le d(z,w)$ and $d(x,w)\le d(z,w)$ by Lemma \ref{lem:closed semiball}, we have that 
	\begin{equation*}
		r = d(z,y) = \frac{1}{2}d(x,y) \le \frac{1}{2}(d(y,w)+d(w,x)
        ) \le d(z,w).
	\end{equation*}
	Thus $w\notin B(z,r)$.
    Hence, $\cSB(y,z)\cap\cSB(x,z)\cap B(z,r)=\emptyset$, and Lemma \ref{lem:ball from semiballs} gives $B(z,r)=\SB(z,x)\cup\SB(z,y)$.
\end{proof}

\section{An estimate for the injectivity radius}
\label{sec:inj-radius}

For now, we will assume in sections \ref{sec:inj-radius}-\ref{sec:metric} that $X$ is a complete, connected smooth Riemannian manifold and $d$ is its Riemannian distance metric.
To emphasize this, we denote the pair we study as $(M,d)$.

We start by developing a crude estimate of the injectivity radius.
We define later an $E$-injectivity set at $p$, denoted $IS_{E,p}$, and show that it is a crude approximation for the ball of injectivity radius at $p$ in the following sense.
\begin{proposition}
	\label{pro:set within injectivity radius}
	Let $p\in M$. 
	Then
	\begin{equation*}
		B(p,conv(p)/12) \subset IS_{E,p} \subset B(p,inj(p)/2).
	\end{equation*}
\end{proposition}
For technical reasons, we require an approximation of the ball of half the injectivity radius at $p$.

Recall that on complete Riemannian manifolds, the injectivity radius at $p$ is equal to the distance from $p$ to the cut locus of $p$.
One can characterize the cut locus $Cut(p)$ of a point $p\in M$ as the closure of the set of all points $q\in M$ for which there exists at least two minimizing geodesic segments from $p$ to $q$.
This leads us to the idea of estimating the injectivity radius at $p$ by estimating how many minimizing geodesic connect $p$ to $q$.
The following condition overcounts the number of minimizing geodesics between $p$ and $q$.
However, it is accurate within the convexity radius.
\begin{definition}
	\label{def:pseudogeodesic}
	We say that the tuple of points $(x,y,z,w)\in M^4$ satisfies the \emph{pseudogeodesic condition} if
	\begin{enumerate}
		\item $y\in Bisec(x,z)$,
		\item $z\in Bisec(y,w)$,
		\item $SB(x,y) \subset SB(y,w)$,
		\item $SB(w,z) \subset SB(z,x)$,
		\item $x\in SB(y,w)$ and
		\item $w\in SB(z,x)$.
	\end{enumerate}
\end{definition}
Conditions (1) and (2) ensure that $d(x,y) = d(y,z) = d(z,w)$.
Conditions (3) and (4) are a way to detect whether there is an angle at $y$ and $z$ respectively, as we'll show in Lemmas \ref{lem:pseudogeodesic condition converse 1} and \ref{lem:pseudogeodesic condition converse 2}.
Conditions (5) and (6) are mostly technical and ensure that $x$ and $w$ are not too close to each other.
\begin{figure}[htb]
	\centering
	\begin{tikzpicture}
		\fill[black!10] (0,0) arc[radius = 4, start angle = 300, end angle = 60] -- cycle;
		\fill[black!20] (-3,{sqrt(3)}) arc[radius = 2, start angle = 300, end angle = 60] -- cycle;
		\draw (0,0) arc[radius = 4, start angle = 300, end angle = 60] -- cycle;
		\draw (-3,{sqrt(3)}) arc[radius = 2, start angle = 300, end angle = 60] -- cycle;
		\draw (-4,{2*sqrt(3)}) -- (0,{2*sqrt(3)});
		\draw (0,{2*sqrt(3)}) -- (2,{2*sqrt(3)});
		\filldraw (-4,{2*sqrt(3)}) circle(1.5pt);
		\node[below] at (-4,{2*sqrt(3)}) {x};
		\filldraw (-2,{2*sqrt(3)}) circle(1.5pt);
		\node[below] at (-2,{2*sqrt(3)}) {y};
		\filldraw (0,{2*sqrt(3)}) circle(1.5pt);
		\node[below] at (0,{2*sqrt(3)}) {z};
		\filldraw (2,{2*sqrt(3)}) circle(1.5pt);
		\node[below] at (2,{2*sqrt(3)}) {w};
		\node at (-2,1) {$SB(y,w)$};
		\node at (-4,2.5) {$SB(x,y)$};
	\end{tikzpicture}
	\caption{Visualising condition (3) of the pseudogeodesic condition. Notice how the smaller semiball is barely contained in the larger.}
	\label{fig:pseudegeodesic true}
\end{figure}
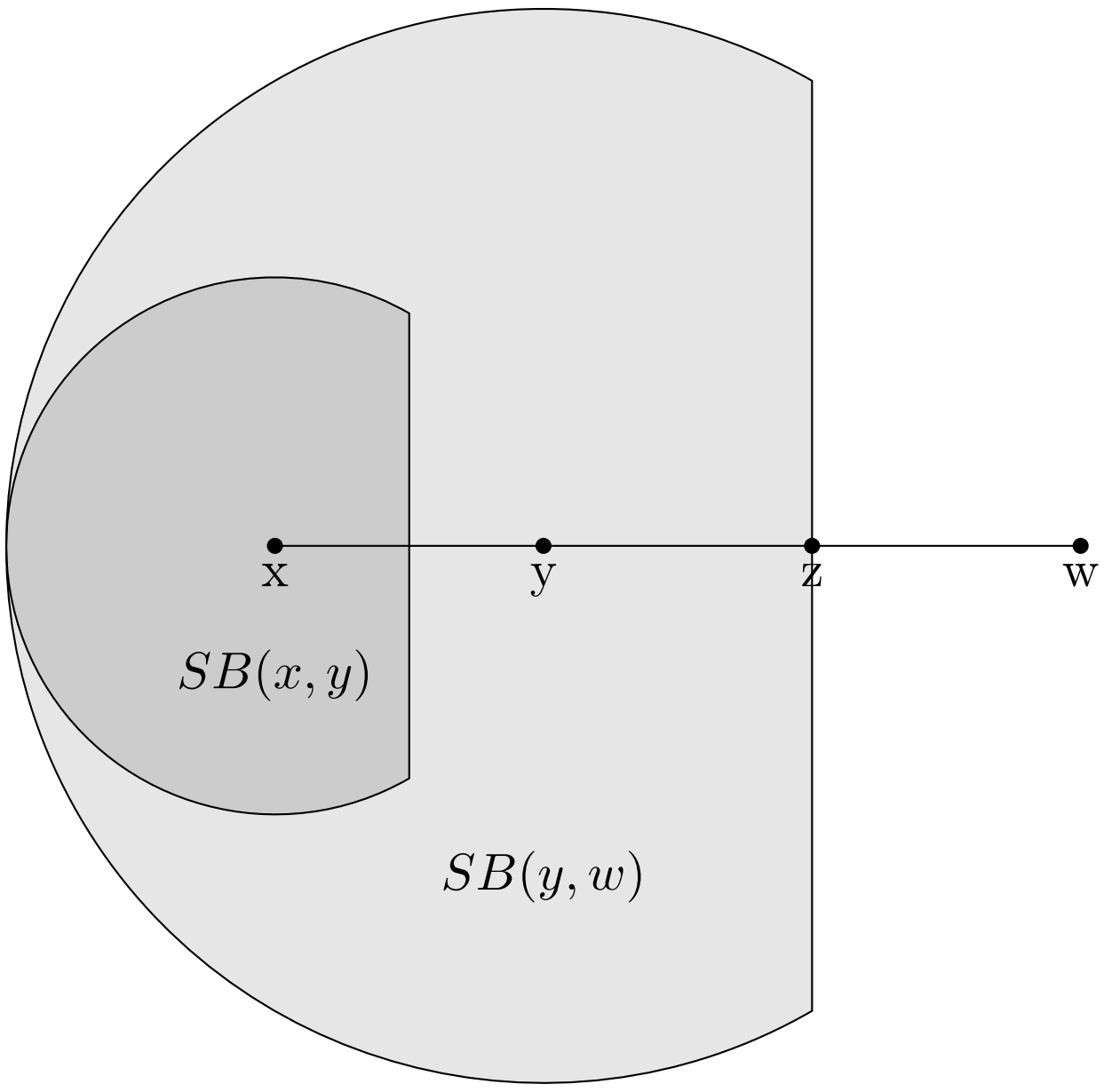
\begin{proposition}
	\label{pro:geodesic thirds}
    Let $\gamma \colon [0,1]\to M$ be a nonconstant minimizing geodesic.
	Then the tuple $(\gamma(0), \gamma(1/3), \gamma(2/3), \gamma(1))$ satisfies the pseudogeodesic condition.
\end{proposition} 
\begin{proof}
	Let $x = \gamma(0)$, $y=\gamma(1/3)$, $z=\gamma(2/3)$ and $w=\gamma(1)$.

    We start by showing the first two conditions.
    Since $\gamma$ is minimizing, the following equalities hold:
	\begin{align*}
	    d(x,y) = d(y,z) = d(z,w),\ 
		d(y,w) = 2d(x,y) \text{ and } d(x,z) = 2d(x,y).
	\end{align*}
    Thus $y\in Bisec(x,z)$ and $z\in Bisec(y,w)$ by Lemma \ref{lem:bisector} and the first two conditions hold.

    We now show condition (3).
	Let $p\in B(x,d(x,y))$.
	Then $d(p, y) < 2 d(x,y) = d(y,w)$.
	We can estimate
	\begin{equation*}
		d(p,w) \ge d(w,x)-d(x,p) > 2d(x,y) = d(y,w) > d(p,y).
	\end{equation*}
	Thus $d(p,y) < d(p,w)$, so $p\in SB(y,w)$ by Lemma \ref{lem:open semiball}, thus $B(x,d(x,y)) \subset SB(y,w)$.
    By Lemma \ref{lem:open semiball}, we have
    \begin{equation}
        SB(x,y) \subset B(x,d(x,y)) \subset SB(y,w).
    \end{equation}
    Hence condition (3) holds.

    Condition (4) is shown by a symmetric argument. Conditions (5) and (6) hold by Lemma \ref{lem:open semiball}, as $d(x,y) = d(y,w)/2$ and $d(z,w) = d(x,z)/2$, and clearly $d(x,y) < d(x,w)$ and $d(w,z) < d(w,x)$.
\end{proof}

Recall that the convexity radius at a point $p$, denoted $conv(p)$, is the supremum of $r$ for which $B(q,r')$ is convex for any $q\in M$ and $r'\le r$ such that $B(q,r') \subset B(p,r)$.
We will now prove that within the convexity radius, the converse holds. 

\begin{proposition}
	\label{pro:pseudogeodesic condition converse}
	Let $(x,y,z,w)\in M$ satisfy the pseudogeodesic condition and $d(x,w) < conv(x)/3$.
	Let $\gamma\colon \left[0,1\right]\to M$ be the minimizing geodesic from $x$ to $w$.
	Then $\gamma(1/3) = y$ and $\gamma(2/3) = z$.
\end{proposition}

For the proof of Proposition \ref{pro:pseudogeodesic condition converse} we record two lemmas.

\begin{lemma}
	\label{lem:pseudogeodesic condition converse 1}
	Let $x,y,z,w\in M$ such that 
	\begin{equation*}
		y\in Bisec(x,z) \text{ and } z\in Bisec(y,w).
	\end{equation*}
	Suppose that $d(x,y) < conv(x)$ and
	\begin{equation*}
		d(x,y) > d(y,w)/2
	\end{equation*}
	Then
	\begin{equation*}
		SB(x,y) \not\subset SB(y,w).
	\end{equation*}
\end{lemma} 
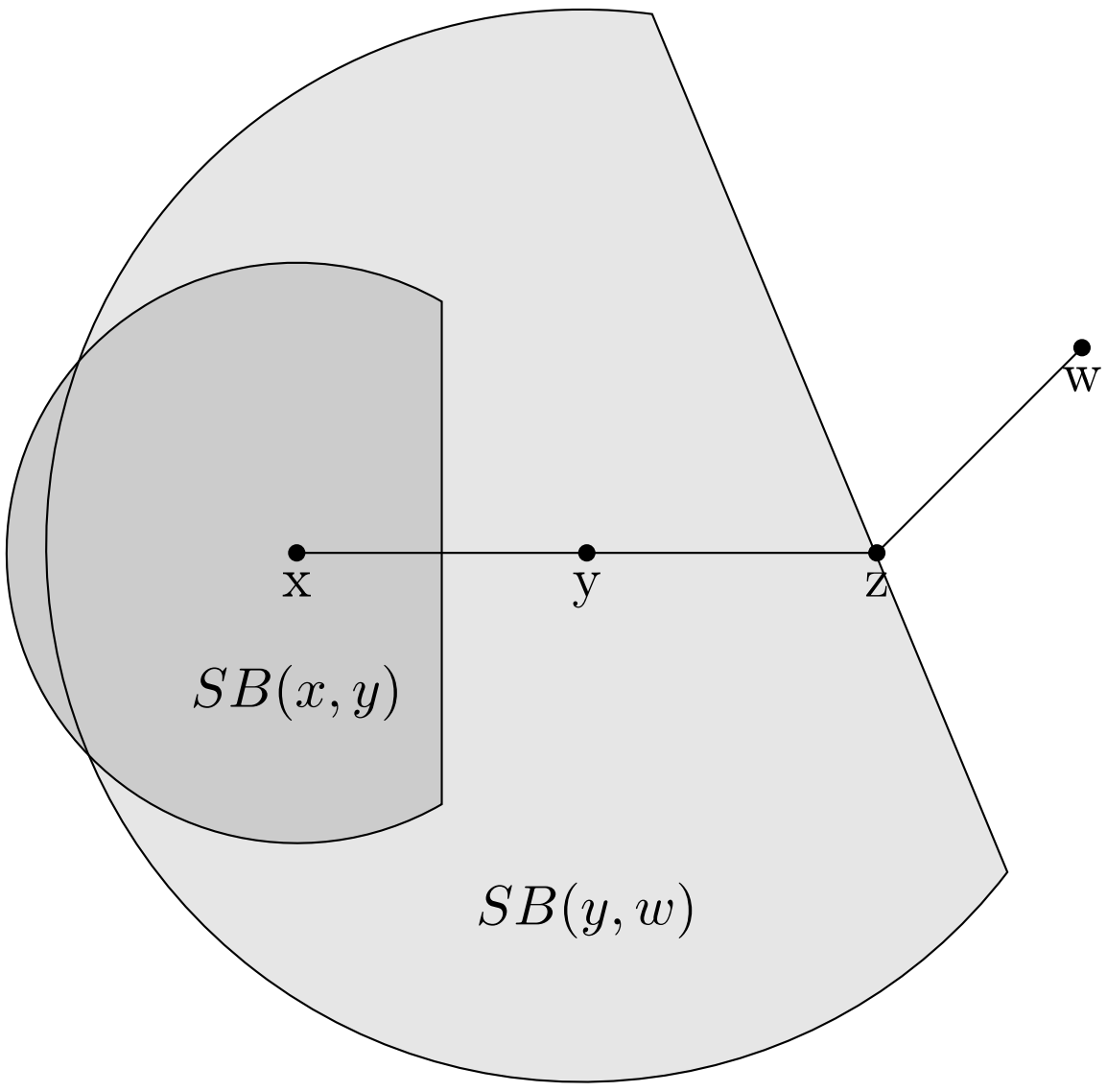
\begin{figure}[htb]
	\centering
	\begin{tikzpicture}
		\fill[black!10] (0.9,{2*sqrt(3)-2.2}) arc[radius = {sqrt(8+4*sqrt(2))}, start angle = 322.5, end angle = 82.5] -- cycle;
		\fill[black!20] (-3,{sqrt(3)}) arc[radius = 2, start angle = 300, end angle = 60] -- cycle;
		\draw (-3,{sqrt(3)}) arc[radius = 2, start angle = 300, end angle = 60] -- cycle;
		\draw (0.9,{2*sqrt(3)-2.2}) arc[radius = {sqrt(8+4*sqrt(2))}, start angle = 322.5, end angle = 82.5] -- cycle;
		\draw (-4,{2*sqrt(3)}) -- (0,{2*sqrt(3)});
		\draw  (0,{2*sqrt(3)}) -- ({sqrt(2)}, {2*sqrt(3)+sqrt(2)});
		\filldraw (-4,{2*sqrt(3)}) circle(1.5pt);
		\node[below] at (-4,{2*sqrt(3)}) {x};
		\filldraw (-2,{2*sqrt(3)}) circle(1.5pt);
		\node[below] at (-2,{2*sqrt(3)}) {y};
		\filldraw (0,{2*sqrt(3)}) circle(1.5pt);
		\node[below] at (0,{2*sqrt(3)}) {z};
		\filldraw ({sqrt(2)},{2*sqrt(3)+sqrt(2)}) circle(1.5pt);
		\node[below] at ({sqrt(2)},{2*sqrt(3)+sqrt(2)}) {w};
		\node at (-2,1) {$SB(y,w)$};
		\node at (-4,2.5) {$SB(x,y)$};
	\end{tikzpicture}
	\caption{The situation of Lemma \ref{lem:pseudogeodesic condition converse 1} illustrated}
	\label{fig:pseudogeodesic false}
\end{figure}
\begin{proof}[Proof of Lemma \ref{lem:pseudogeodesic condition converse 1}]
	Let $r=d(x,y)$.
	Since $d(x,y) < conv(x)$, the geodesic $\gamma\colon [0,r]\to M$ from $y$ to $x$ can be extend to $\widetilde{\gamma}\colon [0,2r]\to M$ while still being a minimizing geodesic.
	Let $s = d(x,y)-d(y,w)/2$.
	Let $p = \widetilde \gamma(2r-s)$.
	By Lemma \ref{lem:open semiball}, $p\notin SB(y,w)$.
	What is left to prove is that $p\in SB(x,y)$.
	Since $\widetilde \gamma$ is minimizing, it is clear that $d(p,x) < d(x,y)$ and $d(p,x) < d(p,y)$.
	Thus $p\in SB(x,y)$ by Lemma \ref{lem:open semiball}.
\end{proof}
\begin{lemma}
	\label{lem:pseudogeodesic condition converse 2}
	Let $x,y,z,w\in M$ such that $y\in Bisec(x,z)$, $z\in Bisec(y,w)$ and $w\in SB(z,x)$.
	Suppose that $d(x,w) < conv(x)/2$ and
	\begin{equation*}
		d(x,y) > d(x,z)/2
	\end{equation*}
	Then
	\begin{equation*}
		SB(w,z) \not\subset SB(z,x).
	\end{equation*}
\end{lemma}
\begin{proof} 
	Since $w\in SB(z,x)$, then $d(x,w) > d(z,w)$ by Lemma \ref{lem:open semiball}.
	Thus $conv(w) \ge conv(x) -d(x,w) > d(x,w) > d(z,w)$.
	Hence we can extend the minimizing geodesic from $z$ to $w$ to twice the length with it still being minimizing. 
	The rest of the argument goes just as in Lemma \ref{lem:pseudogeodesic condition converse 1}.
\end{proof}

\begin{proof}[Proof of Proposition \ref{pro:pseudogeodesic condition converse}]
	The pseudogeodesic condition implies that
	\begin{equation*}
		d(x,z) = 2 d(x,y) = d(y,w),
	\end{equation*}
	by Lemmas \ref{lem:pseudogeodesic condition converse 1} and \ref{lem:pseudogeodesic condition converse 2}.
	Since $d(x,y) < d(x,w) < conv(x)/3$, the minimizing geodesic $\gamma_1$ joining $x$ to $z$ is unique, and its midpoint is $y$.
	Similarly, the minimizing geodesic $\gamma_2$ joining $y$ to $w$ is unique, and its midpoint is $z$.
	Both of these geodesics contain the geodesic from $y$ to $z$, hence one can be extended by the other.
  	Call this extension $\gamma$.
    	Since $d(x,y) < conv(x)/3$, the geodesic from $x$ to $y$ can be extended to thrice the length while still being minimizing.
    	By the uniqueness of geodesics, this extension is exactly $\gamma$.
	Thus $y$ and $z$ split the minimizing geodesic from $x$ to $w$ into thirds.
\end{proof}

Now we can form a set from semiballs that is guaranteed to lie within the ball of injectivity radius centered at a given point.
For technical reasons, we actually require a set within a ball of half the size.
\begin{definition}
	\label{def:E-injectivity set}
	Let $p\in M$.
	Let $A_p$ be the set of points $q\in M$ for which there exists more than one pair of points $(x,y)$ such that $(p,x,y,q)$ satisfies the pseudogeodesic condition.
	Let 
	\begin{equation*}
		S_p = \bigcap_{q\in \overline{A_p}}SB\left(p,q\right).
	\end{equation*}
	The \emph{$E$-injectivity set at $p$}, denoted by $IS_{E,p}$, is defined as
	\begin{equation*}
		IS_{E,p} = S_p\cap \bigcap_{z\in \partial S_p} SB(p,z).
	\end{equation*}
	When the relation $E$ is clear from context, we denote $IS_{E,p}$ as $IS_p$.
\end{definition}
Recall that we aim to prove Proposition \ref{pro:set within injectivity radius}.
The proof is a simple combination of the following two Lemmas corresponding to the two stages of the construction.
\begin{lemma}
	\label{lem:set within injectivity radius}
	Let $p\in M$.
	Let $A_p$ be the set of points $q\in M$ for which there exists more than one pair of points $(x,y)$ such that $(p,x,y,q)$ satisfies the pseudogeodesic condition.
	Then
	\begin{equation*}
		B\big(p,conv(p)/6\big) \subset \bigcap_{q\in \overline{A_p}}SB(p,q)\subset B\big(p,inj(p)\big).
	\end{equation*}
\end{lemma}
\begin{proof}
	Points $q\in M$ for which there exists more than one minimizing geodesic connecting $p$ and $q$ are dense in the cut locus of $p$, see \cite{Bishop}.
	By Proposition \ref{pro:geodesic thirds}, all such points are also in $A_p$.
	Thus $Cut(p) \subset \overline{A_p}$, so
	$d(p,\overline{A_p}) \le d(p, Cut(p)) = inj(p)$.
    If $inj(p) = \infty$, the second inclusion is trivial, so assume that $inj(p) < \infty$.
	Since $M$ is complete, there exists $q\in Cut(p) \subset \overline{A_p}$ such that $d(p,q) = inj(p)$.
	By Lemma \ref{lem:open semiball}, $SB(p,q) \subset B(p,inj(p))$.
	Therefore,
	\begin{equation*}
		\bigcap_{q\in \overline{A_p}} SB(p,q) \subset B\big(p,inj(p)\big).
	\end{equation*}
	This proves the second inclusion.

	Suppose that $d(p,q) < conv(p)/3$ and the tuple $(p,x,y,q)$ satisfies the pseudogeodesic condition. 
	By Lemma \ref{pro:pseudogeodesic condition converse}, $x$ and $y$ split the minimizing geodesic from $p$ to $q$ into thirds.
	Since there exists only one minimizing geodesic joining $p$ to $q$, there exists only one pair of points $(x,y)$ that split the minimizing geodesic into thirds.
	Thus there exists only one pair of points $(x,y)$ for which $(p,x,y,q)$ satisfy the pseudogeodesic condition.
	Hence $q\notin A_p$.
	Thus $d(p,q) \ge conv(p)/3$ for every $q\in \overline{A_p}$. 
	Lemma \ref{lem:open semiball} now implies that $B(p,conv(p)/6) \subset SB(p,q)$ for every $q\in A_p$.
	This proves the first inclusion.
\end{proof}
\begin{lemma}
	\label{lem:smaller set}
	Let $p\in M$ and $A\ne M$ be a set for which there exists $0<r<R\le inj(p)$ such that $B(p,r) \subset A \subset B(p,R)$. Then the set 
	\begin{equation*}
		A' = A\cap \bigcap_{z\in \partial A} SB(p,z).
	\end{equation*}
	satisfies $B(p,r/2) \subset A' \subset B(p,R/2)$.
\end{lemma}
\begin{proof}
	Since $M$ is connected, $\partial A$ is nonempty.
	Let 
	\begin{equation*}
		A' = A\cap \bigcap_{z\in \partial A} SB(p,z).
	\end{equation*}
	The boundary $\partial A$ is contained in $\overline{B}(p,R) \setminus B(p,r)$.
	Thus $d(p,z) \ge r$ for all $z\in \partial A$.
	Hence, by Lemma \ref{lem:open semiball},
	\begin{equation*}
		B(p,r/2) \subset B(p,d(p,z)/2) \subset SB(p,z)
	\end{equation*}
	for all $z\in \partial A$.
	Thus $B(p,r/2) \subset A'$.

	Let $w\in A'$.
	We may assume $w\ne p$.
	Let $\gamma$ be the minimizing geodesic of length $R$ emanating from $p$ and going through $w$.
	Since $\left\lvert \gamma\right\rvert$ is connected, $\gamma(0) = p \in \overset{\circ}{A}$ and $A\subset B(p,R)$,
	$\gamma$ must meet $\partial A$.
	Let $q\in \left\lvert \gamma\right\rvert\cap \partial A$. 
	Then $w\in SB(p,q)$.
	Thus $d(p,w) < d(q,w)$ by Lemma \ref{lem:open semiball}.
	Since $p$, $w$ and $q$ lie on a minimizing geodesic in that order, we have that
	\begin{equation*}
		R \ge d(p,q) = d(p,w)+d(q,w) > 2 d(p,w)
	\end{equation*}
	so $d(p,w) < R/2$.
	Therefore, $A' \subset B(p,R/2)$.
\end{proof}
Having found a set within the injectivity radius, we can determine all small enough balls.
\begin{definition}
	\label{def:grand semiball}
	Let $x,y\in M$.
	The \emph{grand semiball} centered at $x$ with respect to $y$, denoted by $SB^\diamond (x,y)$, is the set
	\begin{equation*}
		SB(x,y) \cup \bigcup_{z\in SB(x,y)} SB(x,z).
	\end{equation*}
\end{definition}
Under suitable conditions, grand semiballs are balls. The condition presented here is techinical so that a later induction can proceed smoothly.
\begin{lemma}
	\label{lem:balls from semiballs}
	For all $x,y\in M$ such that the minimizing geodesic from $y$ to $x$ can be extended to twice  the length while still being minimizing, 
	\begin{equation*}
		B\big(x,d(x,y)\big) = SB^\diamond (x,y).
	\end{equation*}
\end{lemma}
\begin{proof}
	Let $r=d(x,y)$.
	Let $\gamma\colon \left[0,2r\right]\to M$ be a minimizing extension of the minimizing geodesic from $y$ to $x$.
	Let $w\in B(x,d(x,y)) \setminus SB(x,y)$.
	Let
	\begin{equation*}
		z=\gamma\left(r+\frac{r+d(w,x)}{2}\right).
	\end{equation*}
	Then $d(x,w) < d(x,z)$.
	Since $\gamma$ is minimizing, it is clear that $z\in SB(x,y)$.
	From $w\in B(x,d(x,y))$ and $w\notin SB(x,y)$, it follows that $d(y,w)\le d(x,w)$.
	We can estimate
	\begin{equation*}
		d(z,w) \ge d(y,z)-d(y,w) \ge d(y,z) -d(x,w) \ge d(x,y) > d(x,w).
	\end{equation*}
	Thus $w\in SB(x,z)$ by Lemma \ref{lem:open semiball}.

	That all semiballs $SB(x,z)$ are contained in $B(x,d(x,y))$ follows immediately from $z\in SB(x,y)$ and Lemma \ref{lem:open semiball}.
\end{proof}

\section{$E$-geodesics are geodesics}
\label{sec:geodesics}

With smalls balls determined, we can determine the midpoints of small geodesics.
This allows us to reconstruct geodesics.
\begin{definition}
    \label{def:E-midpoint}
    Let $x,z\in M$. A point $y\in M$ is an \emph{$E$-midpoint} of $x$ and $z$ if the following hold:
    \begin{enumerate}
        \item $y\in Bisec(x,z)$
        \item $SB(x,y) \cap SB(z,y) = \emptyset$ 
        \item $SB(y,x)\cup SB(y,z) \subset SB^\diamond (x,z)$
    \end{enumerate}
\end{definition}
\begin{proposition}
	\label{pro:E-midpoint}
    Let $x\in M$ and $z\in IS_x$.
    Then $y\in M$ is an $E$-midpoint of $x$ and $z$ if and only if it is a midpoint of $x$ and $z$.
\end{proposition}
\begin{definition}
	\label{def:E-geodesic segment}
	A path $\gamma \colon [a,b] \to M$ is a \emph{$E$-geodesic segment} if 
	\begin{enumerate}
		\item for all $a<t<s\le b$, $\gamma((t+s)/2)$ is the unique $E$-midpoint of $\gamma(t)$ and $\gamma(s)$ and
		\item for all $t\in (a,b]$, $\gamma((t+a)/2)$ is the unique $E$-midpoint of $\gamma(t)$ and $\gamma(a)$.
	\end{enumerate}
	A path $\gamma \colon I \to M$, where $I$ is an open interval, is an \emph{$E$-geodesic} if, for every $x\in I$ and every open neighbourhood $U\subset I$ of $x$, there exists $a,b\in U$ for which $a < x < b$ and $\gamma|_{[a,b]}$ is an $E$-geodesic segment.
	Further, an $E$-geodesic $\gamma \colon I \to M$ is \emph{maximal} if it is not a proper restriction of another $E$-geodesic. 
\end{definition}
\begin{remark}
	Note the asymmetry in both definitions. Due to this asymmetry, a restriction of an $E$-geodesic segment need not be an $E$-geodesic segment.
\end{remark}
\begin{proposition}
	\label{pro:geodesic characterization}
	Let $x\in M$.
	Let $\gamma\colon \left[0,l\right]\to IS_x$ be a path starting at $x$.
	Then $\gamma$ is an $E$-geodesic segment if and only if $\gamma$ is a nonconstant minimizing geodesic.
\end{proposition}

For the proof of this proposition, we record the following two Lemmas.
\begin{lemma}
	\label{lem:midpoint2}
	Let $x\in M$.
	Let $y,z \in M \setminus \left(\left\{x\right\} \cup Cut(x)\right)$.
	Then $y\in M$ is a midpoint of the minimizing geodesic from $x$ to $z$ if and only if
	\begin{equation*}
		B(y,d(x,y)) \subset B(z,d(x,z)) \quad\text{and} \quad y\in Bisec(x,z).
	\end{equation*}
\end{lemma}
\begin{proof}
	If $d(x,y) \le d(x,z)/2$, then $B(y,d(x,y)) \subset B(z,d(x,z))$.
	This is clearly satisfied if $y$ is a midpoint of the minimizing geodesic from $x$ to $z$.
	By Lemma \ref{lem:bisector}, we also have $y\in Bisec(x,z)$. This proves one direction.

	For the other direction, we prove the contrapositive. 
	Namely, if $y\in Bisec(x,z))$ and $y$ is not the midpoint of the geodesic joining $x$ to $z$, then $B(y,d(x,y)) \not\subset B(x,d(x,z))$.
	Let $\alpha$ be the minimizing geodesic joining $z$ to $x$.
	Let $\beta$ be the minimizing geodesic joining $y$ to $x$.
	By Lemma \ref{lem:bisector}, $d(x,y) = d(y,z)$.
	Since $y$ is not the midpoint of $\alpha$, it is not on $\alpha$.
	Thus the vectors $\alpha',\beta' \in T_xM$ are not parallel.
	Hence $V = span(\alpha',\beta')$ is two dimensional.
	Let $v\in V$ such that $\left\{\alpha', v\right\}$ is an orthonormal basis of $V$ for which $\left\langle v, \beta'\right\rangle > 0$.
	Then there exists $t,s\in \R$ for which $\beta' = t\alpha' +sv$.
	Let $r<-t/s$.
	Let $u = \alpha'+rv$.
	Let $\gamma(t) = \exp_x(tu)$.
	Since $y,z \in M \setminus \left(\left\{x\right\} \cup Cut(x)\right)$, the functions $f\colon M\to \R,\ p\mapsto d(p,y)$ and $g\colon M\to \R,\ p\mapsto d(p,z)$ are smooth in a neighbourhood of $x$.
	Now $Df(\gamma(t)) = \left\langle \beta',u\right\rangle < 0$ and $Dg(\gamma(t)) = \left\langle \alpha', u\right\rangle = 1$.
	Hence these exists some $\varepsilon > 0$ for which $d(y,\gamma(\varepsilon)) < d(x,y)$ and $d(z,\gamma(\varepsilon)) > d(x,z)$.
	So $\gamma(\varepsilon) \in B(y,d(x,y))$ and $\gamma(\varepsilon) \notin B(z,d(x,z))$.
	Thus $B(y,d(x,y)) \not\subset B(x,d(x,z))$.
\end{proof}
This Lemma has technical assumptions to ensure that a further induction goes smoothly.
\begin{lemma}
	\label{lem:midpoint}
	Let $x\in M$.
	Let $w\in B(x,inj(x)/2)$.
	Let $y\in M$ be on the minimizing geodesic from $x$ to $w$. 
	Then $z\in M$ is a midpoint of a minimizing geodesic from $y$ to $w$ if and only if
	\begin{equation*}
		B(z,d(y,z)) \subset B(y,d(y,w)) \quad\text{and} \quad z\in Bisec(y,w).
	\end{equation*}
\end{lemma}
\begin{figure}[htb]
	\centering
	\begin{tikzpicture}
		\filldraw[black!10] (0,0) circle(2);
		\draw (0,0) circle(2);
		\draw (1,0) circle(1);
		\filldraw (0,0) circle(1.5pt);
		\node[right] (Y) at (0,0) {y};
		\filldraw (1,0) circle(1.5pt);
		\node[right] (Z) at (1,0) {z};
		\filldraw (2,0) circle(1.5pt);
		\node[right] (W) at (2,0) {w};

		\filldraw[black!30] (6,0.5) circle({sqrt(1.25)});
		\filldraw[black!10] (5,0) circle(2);
		\draw (5,0) circle(2);
		\draw (6,0.5) circle({sqrt(1.25)});
		\filldraw (5,0) circle(1.5pt);
		\node[right] at (5,0) {y};
		\filldraw (6,0.5) circle(1.5pt);
		\node[right] at (6,0.5) {z};
		\filldraw (7,0) circle(1.5pt);
		\node[right] at (7,0) {w};
	\end{tikzpicture}
	\caption{The situation of Lemma \ref{lem:midpoint} illustrated}
	\label{fig:midpoint}
\end{figure}
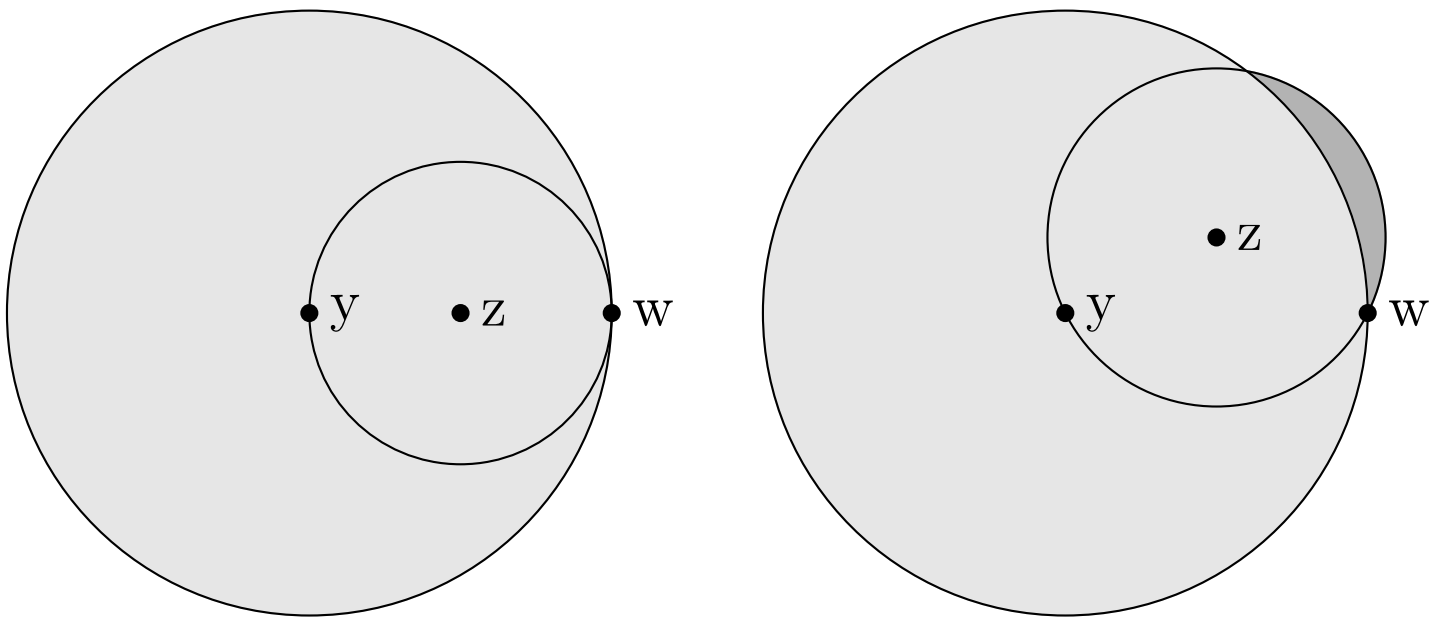
\begin{proof}[Proof of Lemma \ref{lem:midpoint}]
	If $d(y,z) \le d(y,w)/2$, then $B(z,d(z,y)) \subset B(y,d(y,w))$.
	This is clearly satisfied if $z$ is a midpoint of a minimizing geodesic from $y$ to $w$.
	By Lemma \ref{lem:bisector}, we also have $z\in Bisec(y,w)$. This proves one direction.

	For the other direction, we prove the contrapositive.
	Namely, if $z\in Bisec(y,w))$ and $z$ is not the midpoint of the geodesic joining $y$ to $w$, then $B(z,d(y,z)) \not\subset B(y,d(y,w))$.
	Since $x,y$ and $w$ are on a minimizing geodesic in that order, it follows that $B(y,d(y,w)) \subset B(x,d(x,w))$.
	Hence it is enough to show that $B(z,d(y,z)) \not\subset B(x,d(x,w))$.

	Notice that, by the Definition \ref{def:bisector} and Lemma \ref{lem:closed semiball},
	\begin{equation*}
		z\in Bisec(y,w) \subset \overline{SB}(y,w) \subset \overline{B}\left(y, d(y,w)\right) \subset \overline{B}\left(x,d(x,w)\right).
	\end{equation*}
	Thus $d(x,z)\le d(x,w)$.
	By Lemma \ref{lem:bisector}, $d(z,w) \le d(y,w) \le d(x,w)$.
	These, combined with the assumption that $d(x,w) < inj(x)/2$, yield the inequality $d(x,z) + d(z,w) < inj(x)$. 
	Let $r=d(x,z)+d(z,w)$.
	Let $\gamma\colon [0,r]\to M$ be the unit speed minimizing geodesic from $x$ towards $z$.
	Since $z$ is not on the minimizing geodesic connecting $x$ to $w$, we must have that $d(x,z)+d(z,w) > d(x,w)$.
	Let
	\begin{equation*}
		p= \gamma\left(r-\frac{r-d(x,w)}{2}\right).
	\end{equation*}
	Then $d(x,p) > d(x,w)$ and $d(z,p) < d(y,z)$.
	Thus
	\begin{equation*}
		B(z,d(y,z)) \not\subset B(x,d(x,w)).
	\end{equation*}
	This proves the contrapositive.
\end{proof}
\begin{proof}[Proof of proposition \ref{pro:geodesic characterization}]
	Let $\gamma\colon [0,l]\to IS_x$ be a minimizing geodesic starting at $x$.
	Lemmas \ref{lem:ball from semiballs}, \ref{lem:not a midpoint} and \ref{lem:midpoint} imply that $\gamma( (t+s)/2)$ is the unique $E$-midpoint of $\gamma(t)$ and $\gamma(s)$.
	Thus $\gamma$ is an $E$-geodesic segment at $x$.

    Let $\gamma$ be an $E$-geodesic segment at $x$.
	Let $\widetilde \gamma$ be the minimizing geodesic from $x$ to $\gamma(l)$. 
	We now show that $\gamma = \widetilde \gamma$.
	By Proposition \ref{pro:set within injectivity radius}, $IS_x \subset B(x,inj(x)/2)$.
    By definition, $\gamma(l/2)$ is an $E$-midpoint of $\gamma(l)$ and $\gamma(0)$.
	By Lemma \ref{lem:ball from semiballs}, conditions (1) and (2) of Definition \ref{def:E-midpoint} imply that the left hand side of condition (3) is the ball $B(\gamma( l/2), d(\gamma( l/2),\gamma(l)))$.
	By Lemma \ref{lem:balls from semiballs}, the right hand side of condition (3) is the ball $B(\gamma(l),d(\gamma(0),\gamma(l)))$.
	Thus, by Lemma \ref{lem:midpoint2}, $\gamma(l/2)$ is the midpoint of the minimizing geodesic from $\gamma(0)$ to $\gamma(l)$.
	Therefore, $\gamma(l/2) = \widetilde \gamma(l/2)$.

	Applying induction, we see that $\gamma((2n+1)l/2^{k+1})$ is the midpoint the minimizing geodesic connecting $\gamma(nl/2^k)$ and $\gamma\left( (n+1)l/2^k\right)$ for all $0\le n < 2^k$ and all $k\in \N$.
	The case $n=0$ is another application of Lemma \ref{lem:midpoint2}.
	The other cases are an application of Lemma \ref{lem:midpoint}.
	By the uniqueness of geodesics, $\gamma( (2n+1)l/2^{k+1}) = \widetilde \gamma( (2n+1)l/2^{k+1})$ for all $0\le n\le 2^k$ and all $k\in \N$.
	Since numbers of this form are dense in $\left[0,l\right]$ and $\gamma$ and $\widetilde \gamma$ are continuous, $\gamma = \widetilde \gamma$.
\end{proof}
We obtain Proposition \ref{pro:E-midpoint} as a corollary.
\begin{remark}
	Even though we get a geodesic joining $x$ to $y$, we do not know the speed of that geodesic.
\end{remark}
\begin{proposition}
	\label{pro:maximal geodesic}
	Let $\gamma\colon \R\to M$ be a path.
	Then $\gamma$ is a $E$-geodesic if and only if it is a nonconstant geodesic.
\end{proposition}
\begin{proof}
	Let $\gamma\colon I\to M$ be an $E$-geodesic.
	Let $t\in I$.
	Let
	\begin{equation*}
		U = \gamma^{-1} B(\gamma(t),conv(\gamma(t))/25).
	\end{equation*}
	Let $a,b\in U$ such that $a < t < b$ and $\gamma|_{[a,b]}$ is an $E$-geodesic segment.
	%We may assume $b-t \le t-a$.
	Now, for all $s\in [a,b]$,
	\begin{align*}
		d(\gamma(s),\gamma(a)) & < d(\gamma(s),\gamma(t)) + d(\gamma(a),\gamma(t))\\
						   & = \frac{12d(\gamma(s),\gamma(t)) + 13d(\gamma(a),\gamma(t)) - d(\gamma(a),\gamma(t))}{12} \\
							  & < \frac{conv(\gamma(t)) - d(\gamma(a),\gamma(t))}{12}\le \frac{conv(\gamma(a))}{12}.
	\end{align*}
	By Proposition \ref{pro:set within injectivity radius}, the image of $\gamma|_{[a,b]}$ lies in $IS_{\gamma(a)}$.
	Proposition \ref{pro:geodesic characterization} now implies that $\gamma|_{[a,b]}$ is a minimizing geodesic. 
	Therefore, $\gamma$ is locally minimizing at $\gamma(t)$. Since $t$ was arbitrary, $\gamma$ is locally minimizing and therefore a geodesic.

	The other implication is shown using a similar argument. 
	Let $\gamma\colon I \to M$ be a nonconstant geodesic.
	Let $t\in I$.
	Let $U\subset I$ be an open neighbourhood of $t$.
	Let $a,b\in U$ such that $a < t < b$ and $\gamma|_{[a,b]}$ is minimizing.
	Let $\varepsilon > 0$ such that $t-\varepsilon\in [a,b]$ and $d(\gamma(t-s),\gamma(t)) < conv(\gamma(t))/25$ for all $0 < s \le \varepsilon$.
	Let $\delta > 0$ such that $t+\delta \in [a,b]$ and $d(\gamma(t+s),\gamma(t)) < d(\gamma(t-\varepsilon),\gamma(t))$ for all $0 < s \le \delta$.
	Now 
	\begin{align*}
		d(\gamma(s),\gamma(t-\varepsilon)) & < 2 d(\gamma(t-\varepsilon),\gamma(t)) \\
						   & = \frac{25d(\gamma(t-\varepsilon),\gamma(t)) - d(\gamma(t-\varepsilon),\gamma(t))}{12} \\
							  & < \frac{conv(\gamma(t)) - d(\gamma(t-\varepsilon),\gamma(t))}{12}\le \frac{conv(\gamma(t-\varepsilon)}{12}
	\end{align*}
	for all $s\in [t-\varepsilon,t+\delta]$.
	By Proposition \ref{pro:set within injectivity radius}, the image of $\gamma|_{[t-\varepsilon,t+\delta]}$ lies in $IS_{\gamma(t-\varepsilon)}$.
	Proposition \ref{pro:geodesic characterization} now implies that $\gamma|_{[t-\varepsilon,t+\delta]}$ is an $E$-geodesic segment. 
	Since $t$ was arbitrary, $\gamma$ is an $E$-geodesic.
\end{proof}

\section{Constructing the metric}
\label{sec:metric}

To determine the metric from all geodesic, we need to determine the relative speeds of geodesics.
For this purpose, we also fix a reference geodesic.

\begin{definition}
	\label{def:normalized manifold}
	Let $M$ be a complete connected Riemannian manifold and $\gamma\colon \R\to M$ be a nonconstant geodesic.
	We call the pair $(M,\gamma)$ \emph{a normalized manifold}.
\end{definition}

A geodesic on a normalized manifold has a well-defined speed.

\begin{definition}
\label{def:relative speed}
The \emph{relative speed of a nonconstant geodesic $\alpha$ on a normalized manifold $(M,\gamma)$} is 
\[
s_\gamma(\alpha) = \lim_{t\to 0} \frac{D_{x,t}(\alpha,\beta) D_{y,t}(\beta,\gamma)}{t^2},
\]
where $\beta$ is a nonconstant geodesic having intersection point $x$ with $\alpha$ and intersection point $y$ with $\gamma$ and we have defined 
\[
D_{z,t}(\alpha',\beta') = \inf \{ s\ge 0 \colon \beta'(r'+s) \not\in SB^\diamond(\alpha'(r),\alpha'(r+t)) \},
\]
for geodesics $\alpha'$ and $\beta'$ having intersection point $z=\alpha'(r)=\beta'(r')$. 
If $\alpha$ is constant, we define $s_{\gamma}(\alpha) = 0$.
\end{definition}

Before proving that relative speed $s_\gamma(\alpha)$ is well-defined, we give the definition of associated metric and the statement of the main theorem of this section.
\begin{definition}
	\label{def:E-metric}
	Let $(M,\gamma)$ be a normalized manifold.
	For all $x,y\in M$, let $\Gamma_{x,y}$ be the set of all $E$-geodesics that pass through both $x$ and $y$.
	Define $\widetilde d\colon M\times M \to [0,\infty )$ to be
	\begin{equation*}
		\widetilde{d}(x,y) = \inf \left\{s(\alpha) \inf_{} \left\{t\in [0,\infty ) : \alpha(t) = y \text{ or } \alpha(-t) = y \right\} \colon \alpha \in \Gamma_{x,y} \right\}.
	\end{equation*}
\end{definition}

\begin{theorem}
	\label{the:identification theorem}
	Let $(M,\gamma)$ be a normalized manifold.
	Let $d$ be the Riemannian distance metric on $M$.
	Then $d = \left\lvert \gamma'\right\rvert \widetilde d$.
\end{theorem}

To show that the relative speed of a geodesic is well-defined, we prove the following theorem, which simulataneously gives the crux of the proof of the main theorem.

\begin{proposition}
	\label{pro:relative speed}
	Let $(M,\gamma)$ be a normalized manifold.
	Let $x\in M$.
	Let $\alpha$ be an $E$-geodesic at $x$.
	Then
	\begin{equation*}
		s(\alpha) = \frac{\left\lvert \alpha'\right\rvert}{\left\lvert \gamma'\right\rvert}.
	\end{equation*}
\end{proposition}
\begin{proof}
	Let $\beta$ be an $E$-geodesic which intersects $\alpha$ at $x$ and $\gamma$ at $y$.
	It is easier to show the limits
	\begin{equation*}
		\lim_{t\to 0} \frac{D_{x,t}(\alpha,\beta)}{t} = \frac{\left\lvert \alpha'\right\rvert}{\left\lvert \beta'\right\rvert}
		\quad \text{and}\quad
		\lim_{t\to 0} \frac{D_{y,t}(\beta,\gamma)}{t} = \frac{\left\lvert \beta'\right\rvert}{\left\lvert \gamma'\right\rvert}
	\end{equation*}
	separately.
	We may assume $\alpha(r)= x = \beta(r')$. 
	Let $t > 0$ such that $\left\lvert \alpha'\right\rvert t < conv(x)$.
	Then $SB^\diamond (x,\alpha(r+t)) = B(x,\left\lvert \alpha'\right\rvert t)$ by Lemma \ref{lem:balls from semiballs}.
	Thus
	\begin{align*}
		D_{x,t}(\alpha,\beta) &= \inf \{ s\ge 0 \colon \beta(r'+s) \not\in SB^\diamond(\alpha(r),\alpha(r+t)) \} \\
				      &= \inf \left\{ s\ge 0 \colon \beta(r'+s) \notin B\left(x,\left\lvert \alpha'\right\rvert t\right)\right\} \\
				      &= \inf \left\{s\ge 0\colon d(x,\beta(r'+s)) \ge \left\lvert \alpha'\right\rvert t.\right\}
	\end{align*}
	Let $\widetilde t = \left\lvert \alpha'\right\rvert t/\left\lvert \beta'\right\rvert$.
	Since $\left\lvert \alpha'\right\rvert t< conv(x)$, the geodesic $\beta|_{[r',\widetilde t]}$ is minimizing.
	Thus $d(x,\beta(r'+s) ) < \left\lvert \alpha'\right\rvert t$ for all $s < \widetilde t$ and $d(x,\beta(r'+\widetilde t)) = \left\lvert \alpha'\right\rvert t$.
	Hence $D_{x,t}(\alpha,\beta) = \widetilde t$ and so $\lim_{t\to 0 }D_{x,t}(\alpha,\beta) /t = \left\lvert \alpha'\right\rvert/\left\lvert \beta'\right\rvert$.

	A similar argument shows that $\lim_{t\to 0 } D_{y,t}(\beta,\gamma) = \left\lvert \beta'\right\rvert/\left\lvert \gamma'\right\rvert$.
	Thus
	\begin{equation*}
		s(\alpha) = \lim_{t\to 0 } \frac{D_{x,t}(\alpha,\beta)D_{y,t}(\beta,\gamma}{t^2}= \lim_{t\to 0 }\frac{D_{x,t}(\alpha,\beta)}{t} \lim_{t\to 0 }\frac{D_{y,t}(\beta,\gamma)}{t} = \frac{\left\lvert \alpha'\right\rvert}{\left\lvert \gamma'\right\rvert}.
	\end{equation*}
\end{proof}

\begin{proof}[Proof of Theorem \ref{the:identification theorem}]
    By Proposition \ref{pro:maximal geodesic}, the set $\Gamma_{x,y}$ is the set of all geodesics $\alpha$ for which $\alpha(0) = x$ and which pass through $y$.
	By Proposition \ref{pro:relative speed}, the quantity $s(\alpha)$ is equal to $\left\lvert \alpha'\right\rvert/\left\lvert \gamma'\right\rvert$.
	Thus the quantity 
    \begin{equation*}
        \left\lvert \gamma'\right\rvert s(\alpha) \inf \left\{t\in [,0,\infty ) : \alpha(t) = y \text{ or } \alpha(-t) = y \right\}
    \end{equation*}
    is equal to the distance from $x$ to $y$ along $\alpha$ in the original metric $d$ for any $\alpha\in \Gamma_{x,y}$.
	Since $M$ is complete, the distance between $x$ and $y$ is realized by a minimizing geodesic segment.
	Hence $d(x,y) = \left\lvert \gamma'\right\rvert\widetilde d(x,y)$.
\end{proof}
Theorem \ref{the:main theorem} is then a straightforward corollary.

\section{Stability of the map from the metric $d$ to the relation $E_d$}
\label{sec:stability}

We prove Lipschitz-stability for the forward problem.
In the following statement, if $(X,d)$ is a metric space, then let $\widehat d$ be the metric on $X^3$ induced by $d$ and $d_{H_{\widehat d}}$ is the Hausdorff distance for sets in $X^3$ induced by the metric $\widehat d$.
\begin{theorem}[Forward stability]
	\label{th:forward stability}
	Let $(X,d_1)$ and $(X,d_2)$ be length spaces where every pair of points can be joined by a minimizing path.
	Then, for $k=1,2$,
	\begin{equation*}
		d_{H_{\widehat d_k}} ( E_1, E_2) \le 6 \sup_{x,y\in X} \left\lvert d_1(x,y)-d_2(x,y)\right\rvert.
	\end{equation*}
\end{theorem}

We begin with a lemma.
The main point of it is that certain inequalities are preserved when moving along a minimizing path.
\begin{lemma}
	\label{lem:monotonic on geodesic}
	Let $(X,d)$ be a metric space and $\gamma\colon [0,1] \to X$ a minimizing path.
	Let $x\in X$.
	Then, for all $t\in [0,1]$,
	\begin{equation*}
		d(\gamma(0),\gamma(t)) - d(\gamma(t), x) \le d(\gamma(0), \gamma(1)) - d(\gamma(1),x).
	\end{equation*}
\end{lemma}
\begin{proof}
	Let $t\in [0,1]$.
	Since $\gamma$ is a minimizing path, 
	\begin{equation*}
		d(\gamma(0),\gamma(t)) = d(\gamma(0),\gamma(1)) - d(\gamma(t),\gamma(1)).
	\end{equation*}
	Now, by the triangle inequality,
	\begin{equation*}
		d(\gamma(1),x) \le d(\gamma(t),\gamma(1)) + d(\gamma(t),x).
	\end{equation*}
	Combining these yields
	\begin{align*}
		d(\gamma(0),\gamma(t)) - d(\gamma(t), x) &= d(\gamma(0),\gamma(1))-d(\gamma(t),\gamma(1)) - d(\gamma(t),x) \\
							 &\le d(\gamma(0), \gamma(1)) - d(\gamma(1),x).
	\end{align*}
\end{proof}

\begin{proof}[Proof of Theorem \ref{th:forward stability}]
	If the supremum is not finite, there is nothing to prove, so assume that 
	\begin{equation*}
		\sup_{x,y\in X}\left\lvert d_1(x,y)-d_2(x,y)\right\rvert = \varepsilon.
	\end{equation*}
	It is enough to show that
	\begin{equation}
    \label{eq:Hausdorff-1}
		\widehat d_1((x,y,z), E_2) \le 6\varepsilon \text{ for all } (x,y,z)\in E_1
	\end{equation}
	and
	\begin{equation}
    \label{eq:Hausdorff-2}
		\widehat d_1((x,y,z), E_1) \le 6\varepsilon \text{ for all } (x,y,z)\in E_2.
	\end{equation}

	We show first that \eqref{eq:Hausdorff-1} holds. Let $(x,y,z)\in E_1$ and observe that  
	\begin{equation*}
		d_2(x,y) \le d_1(x,y) + \varepsilon \le d_1(x,z)+\varepsilon \le d_2(x,z) +2\varepsilon.
	\end{equation*}
    
	We have two cases. Suppose first that $d_2(x,y) > 4 \varepsilon$ and let $\gamma\colon [0,R] \to X$ be a unit speed minimizing path relative to $d_2$ connecting $x$ to $y$.
	Let $\widetilde x = \gamma(2\varepsilon)$ and $\widetilde y = \gamma(R-2\varepsilon)$. Then $(\widetilde x, \widetilde y,z) \in E_2$. Indeed, 
	\begin{equation*}
		d_2(x,\widetilde y) = d_2(x,y)-2\varepsilon \le d_2(x,z).
	\end{equation*}
	Thus, by Lemma \ref{lem:monotonic on geodesic}, 
	\begin{equation*}
		d_2(x,\widetilde y) \le d_2(\widetilde y,z) +2 \varepsilon.
	\end{equation*}
	and
	\begin{equation*}
		d_2(\widetilde x,\widetilde y) \le d_2(\widetilde x,z).
	\end{equation*}
	Thus 
	\begin{align*}
		d_2(\widetilde x, \widetilde y) = d_2(x,\widetilde y)-2\varepsilon \le d_2(\widetilde y, z).
	\end{align*}
	Hence $(\widetilde x,\widetilde y, z)\in E_2$.
	\begin{figure}[htb]
		\centering
		\begin{tikzpicture}
			\coordinate (x) at (-1,1.5);
			\coordinate (y) at (-1,-1.5);
			\coordinate (z) at (1,0);
			\coordinate (a) at ($ (x)!0.2!(y) $);
			\coordinate (b) at ($ (x)!0.8!(y) $);
			\draw (z) -- (x) -- (y) -- cycle;
			\draw (z) -- (a) -- (b) -- cycle;
			\filldraw (x) circle(1.5pt);
			\node[left] at (x) {$x$};
			\filldraw (y) circle(1.5pt);
			\node[left] at (y) {$y$};
			\filldraw (z) circle(1.5pt);
			\node[right] at (z) {$z$};
			\filldraw (a) circle(1.5pt);
			\node[left] at (a) {$\widetilde x$};
			\filldraw (b) circle(1.5pt);
			\node[left] at (b) {$\widetilde y$};
		\end{tikzpicture}
		\caption{We shrink the triangle $xyz$ by moving $x$ and $y$ closer to each other.}
		\label{fig:shrunk triangle}
	\end{figure}
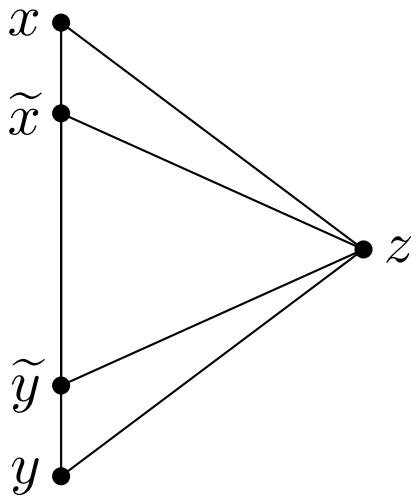

	Since $d_1(y,\widetilde y) \le d_2(y,\widetilde y) +\varepsilon = 3\varepsilon$ and $d_1(x,\widetilde x) \le d_2(x,\widetilde x) +\varepsilon = 3\varepsilon$, we have that
	\begin{equation*}
		\widehat d_1\left( (x,y,z), (\widetilde x,\widetilde y ,z)\right) \le 6 \varepsilon.
	\end{equation*}
	Hence $\widetilde d_1( (x,y,z) , E_2) \le 6\varepsilon$.
    
	If instead $d_2(x,y) \le 4 \varepsilon$, then choose $\widetilde y = x$.
	It is clear that $(x,x,z)\in E_2$.
	Now $d_1(y,\widetilde y) \le 5 \varepsilon$, so
	\begin{equation*}
		\widehat d_1\left( (x,y,z), (x,\widetilde y ,z)\right) \le 5\varepsilon .
	\end{equation*}
	Hence again $\widehat d_1( (x,y,z) , E_2) \le 6\varepsilon$. This concludes the proof of \eqref{eq:Hausdorff-1}.

    \medskip
    We show now that \eqref{eq:Hausdorff-2} holds. Let $(x,y,z) \in E_2$.
	Then
	\begin{equation*}
		d_1(x,y) \le d_2(x,y) + \varepsilon \le d_2(x,z)+\varepsilon \le d_1(x,z) +2\varepsilon.
	\end{equation*}
	Suppose $d_1(x,y) > 4 \varepsilon$.
	Let $\gamma\colon [0,R] \to X$ be a unit speed minimizing path relative to $d_1$ connecting $x$ to $y$.
	Let $\widetilde x = \gamma(2\varepsilon)$ and $\widetilde y = \gamma(R-2\varepsilon)$.
	Then
	\begin{equation*}
		d_1(x,\widetilde y) = d_1(x,y)-2\varepsilon \le d_1(x,z).
	\end{equation*}
	By Lemma \ref{lem:monotonic on geodesic}, 
	\begin{equation*}
		d_1(x,\widetilde y) \le d_1(\widetilde y,z) +2 \varepsilon
	\end{equation*}
    	and
	\begin{equation*}
		d_1(\widetilde x,\widetilde y) \le d_1(\widetilde x,z).
	\end{equation*}
	Thus 
	\begin{align*}
		d_1(\widetilde x, \widetilde y) = d_1(x,\widetilde y)-2\varepsilon \le d_1(\widetilde y, z).
	\end{align*}
	so $(\widetilde x,\widetilde y, z)\in E_1$.
	Now $d_1(x,\widetilde x) = 2 \varepsilon$ and $d_1(y,\widetilde y) = 2\varepsilon$.
	Thus
	\begin{equation*}
		\widehat d_1\left( (x,y,z), (\widetilde x,\widetilde y ,z\right) \le 4\varepsilon.
	\end{equation*}
	If instead $d_1(x,y) \le 4 \varepsilon$, then choose $\widetilde y = x$.
	It is clear that $(x,x,z)\in E_1$.
	Now 
	\begin{equation*}
		\widehat d_1\left( (x,y,z), (x,\widetilde y ,z)\right) \le 4\varepsilon .
	\end{equation*}
	Hence $\widehat d_1( (x,y,z) , E_1) \le 6\varepsilon$
\end{proof}

{\bf AI statement.} We have used  ChatGPT 6.0 and Claude Fable 5.1. 
The AI models have not been used produce any proofs or mathematical arguments. The models
have been used only in language processing and proofreading the manuscript.

{\bf Acknowledgments.}
M.~Lassas was partially supported by the Advanced Grant project 101097198 of the European Research Council, Centre of Excellence of Research Council of Finland (grant 336786) and the FAME flagship of the Research Council of Finland (grant 359186). 
M.~Laurikainen was supported by the Finnish Ministry of Education and Culture’s Pilot for Doctoral Programmes (Pilot project Mathematics of Sensing, Imaging and Modelling).
P.~Pankka was partially supported by the Center of Excellence FiRST (grant 364217).
 The views and opinions expressed are those of the authors only and do not necessarily reflect those of the funding agencies or the EU.

\printbibliography
\end{document}